\documentclass[reqno,12pt]{amsart}
\usepackage[latin1]{inputenc}
\usepackage{amsmath,amssymb,amsthm,ascmac}
\usepackage[mathscr,mathcal]{eucal}
\usepackage{latexsym}
\usepackage{enumerate}
\usepackage{graphicx}
\usepackage{mathrsfs}
\usepackage{here}
\usepackage{comment}
\usepackage{mathtools}
\usepackage{nccmath}
\usepackage{amsfonts}
\usepackage[margin=35truemm]{geometry}
\usepackage{xcolor}
\usepackage{pdfpages}
\usepackage{caption}
\usepackage{enumitem}

\allowdisplaybreaks

\theoremstyle{definition}
\newtheorem{thm}{Theorem}[section]
\newtheorem{mainthm}{Theorem}

\newtheorem{prop}[thm]{Proposition}
\newtheorem{defi}[thm]{Definition}
\newtheorem{cor}[thm]{Corollary}
\newtheorem{lem}[thm]{Lemma}
\newtheorem{remark}[thm]{Remark}

\def\H{\mathscr{H}}

\def\Z{\mathbb Z}
\def\N{\mathbb N}

\def\e{\varepsilon}
\def\coloneq{\mathrel{\mathop:}=}

\makeatletter
\@addtoreset{equation}{section}

\title[Equilibrium states for $\SS$-graph shifts]{\large Equilibrium states and weak Gibbs measures for $\mathcal{S}$-graph shifts\\}
\author[M. YAMASHITA]{MIKI YAMASHITA}
\date{}

\begin{document}

\pagestyle{headings}
\thispagestyle{empty}

\def\bx{\boldsymbol{x}}
\def\by{\boldsymbol{y}}
\def\bz{\boldsymbol{z}}
\def\bp{\boldsymbol{p}}
\def\bq{\boldsymbol{q}}
\def\bj{\boldsymbol{j}}

\def\a{\alpha} 
\def\b{\beta} 
\def\A{\mathcal{A}} 
\def\s{\sigma}
\def\[{\lbrack} 
\def\]{\rbrack}
\def\Xab{X^{\alpha, \beta}} 
\def\Sab{\Sigma^{\alpha, \beta}} 
\def\Lab{\mathcal{L}^{\alpha, \beta}} 
\def\Tab{T_{\alpha, \beta}} 
\def\Pa{\mathcal{P}^a} 
\def\Pb{\mathcal{P}^b} 
\def\P{\mathcal{P}} 
\def\pth{\textsf{pth}} 
\def\vtx{\textsf{vtx}} 
\def\Zab{z^{\a, \b}} 
\def\M{2\Zab(b_1)+7} 
\def\Gab{\mathcal{G}^{\a, \b}} 
\def\Vab{\mathcal{V}^{\a, \b}}
\def\Eab{\mathcal{E}^{\a, \b}}
\def\Ea{\textbf{E1}\,\,}
\def\Eb{\textbf{E2}\,\,}
\def\Ec{\textbf{E3}\,\,}
\def\Ed{\textbf{E4}\,\,}
\def\B{\mathcal{B}}
\def\Si{\Sigma}
\def\L{\mathcal{L}}
\def\G{\mathcal{G}}
\def\D{\mathcal{D}}
\def\v{\varphi}
\def\ceq{\coloneq}
\def\La{\Lambda}
\def\W{\mathcal{W}}
\def\H{\mathcal{H}}
\def\Assdecom{{\bf A1}}
\def\AssWSP{{\bf A2}}
\def\AssLtoG{{\bf A5}}
\def\AssBowG{{\bf A3'}}
\def\AssBowL{{\bf A3}}
\def\Asspregap{{\bf A4}}
\def\ad{{\bf A4}}
\def\Cp{\mathcal{C}^p}
\def\Cs{\mathcal{C}^s}
\def\SS{\mathcal{S}}
\def\U{\mathcal{U}}
\def\Bow{{\rm Bow}}
\def\V{\mathcal{V}}
\def\E{\mathcal{E}}


\begin{abstract}
In this paper, we give a sufficient condition and a necessary condition for an equilibrium state of a potential on a shift space satisfying certain assumptions to be a weak Gibbs measure.

As a concrete application of these results, we study equilibrium states for potentials with the Bowen property on $\mathcal{S}$-graph shifts, which are generalizations of $S$-gap shifts and were introduced by Dillon \cite{Dil22}. 
We show that every potential with the Bowen property on an irreducible $\mathcal{S}$-graph shift has a unique equilibrium state. Furthermore, we provide a necessary and sufficient condition for the equilibrium state to be a weak Gibbs measure.
\end{abstract}

\maketitle

\section{Introduction}
In this paper, we study equilibrium states on certain shift spaces over finite alphabets. 
If an expansive homeomorphism of a compact metric space has the specification property, then every equilibrium state of a potential with the Bowen property is a Gibbs measure \cite{HR92}. 
However, many dynamical systems, including shift spaces, do not have the specification property. 
Accordingly, the stochastic properties of maps satisfying a weak form of specification have been studied. 

Yuri introduced the concept of weak Gibbs measures for the class of piecewise $C^0$-invertible systems with finite range structure \cite{Yur021,Yur022,Yur03}.
Subsequently, several notions of weak Gibbs measures for dynamical systems have been introduced and studied \cite{BV17,PS18,PS20}. 
In \cite{PS22}, Pfister and Sullivan gave a necessary and sufficient condition on $\beta$ for every equilibrium state of a potential with bounded total oscillations on the natural extension of a $\beta$-shift to be a weak Gibbs measure in the sense of Definition~\ref{defweakGibbs}. 

On the other hand, Climenhaga, Thompson, and others have studied equilibrium states on shift spaces and their Gibbs properties on certain collections of words, using decompositions of words \cite{CT12,CT13,CTY17,Cli18,CD25,Cli26}.
Here, we say that an invariant probability measure $\nu$ has the Gibbs property for a potential $\v$ on a collection $\D$ of words if there exists a constant $C>0$ such that
\begin{align*}
    C^{-1}\leq
    \frac{\nu([w])}{\exp(-|w|P(\v)+S_{|w|}\v(x))}
    \leq C
\end{align*}
for every $w\in\D$ and $x\in[w]$, where $[w]$ is a cylinder set of $w$.
However, this property alone does not tell us whether an equilibrium state is a weak Gibbs measure in the sense of Definition~\ref{defweakGibbs}.
It is therefore natural to investigate conditions under which equilibrium states are, or are not, weak Gibbs measures.

In this paper, following the approach of these studies, we consider a shift space whose language admits a decomposition satisfying certain assumptions.
In this setting, we provide a sufficient condition and a necessary condition for an equilibrium state of a potential with the Bowen property to be a weak Gibbs measure.
Our sufficient condition is characterized by the minimum length $t(w)$ needed to extend a word $w$ to a ``good'' word (see \eqref{t(w)}). 
We formulate our necessary condition in terms of $z(w)$, which measures how far extensions of $w$ are restricted to ``bad'' words, i.e., words belonging to a certain collection with small pressure (see \eqref{z(w)}).
Note that, for two-sided shift spaces, the uniqueness of the equilibrium state holds under weaker assumptions than those of \cite[Theorem~C]{CT13}, \cite[Theorem~1.1]{Cli18} and \cite[Theorem~2.7]{CD25} (see Theorem~\ref{mainunique}).

Moreover, as a concrete example to which our framework applies, we consider $\SS$-graph shifts introduced by Dillon \cite{Dil22}. 
$\SS$-graph shifts are defined by a finite directed graph together with an assignment of a set of natural numbers to each vertex. 
This class includes $S$-gap shifts.
We show that every potential with the Bowen property on an irreducible $\SS$-graph shift has a unique equilibrium state. 
Furthermore, we obtain a necessary and sufficient condition for this equilibrium state to be a weak Gibbs measure in terms of the relative gaps between consecutive elements of the sets assigned to the vertices.

The remainder of this paper is organized as follows.
In Section~2, we introduce some basic definitions and state Theorem~A.
We then define $\SS$-graph shifts and state Theorem~B in Section~3.
In Section~4, we obtain estimates for the measures of cylinder sets and prove Theorem~\ref{mainweak}.
The proof of Theorem~\ref{mainS} is given in Section~5. 
Finally, in Section~6, we prove Theorem~\ref{mainunique} on the uniqueness of equilibrium states.

\section{Definitions and main result in general setting}
\subsection{Definitions}
Let $\A\subset\N_0$ be a finite set. 
In this paper, we consider a shift space $\Si\subset\A^\Z$. 
We denote the language of the shift by $\L$ and $\L_n\coloneq\{w\in\L:|w|=n\}$, where $|w|$ is the length of $w$. 
For each word $w\in\L$, we define a {\it cylinder set of $w$} by
\begin{align*}
    [w]\ceq\{x\in\Si:x_0\cdots x_{|w|-1}=w\}.
\end{align*}
Let $\v$ be a continuous function on $\Si$. 
For $w\in\L_n$ we define 
\begin{align*}
    \varphi_n(w)\coloneq\sup_{x\in[w]}S_n\varphi(x),
\end{align*}
where $S_n\v(x)=\v(x)+\v(\s x)+\cdots+\v(\s^{n-1}x)$.
For $\D\subset\L$ we define
\begin{align*}
    \Lambda_n(\D,\v)\coloneq\sum_{w\in\D_n}\exp\v_n(w),
\end{align*}
where $\D_n=\D\cap\L_n$. 
Furthermore, we define 
\begin{align*}
    P(\D,\v)\coloneq\limsup_{n\to\infty}\frac{1}{n}\log\Lambda_n(\D,\v)
\end{align*}
and $P(\v)=P(\L,\v)$, which is called the {\it topological pressure at $\v$}.

\begin{defi}
    For $\v\in C(\Si)$, $\D\subset\L$ and $n\in\N$, we set 
    \begin{align*}
        V_n(\D,\v)\ceq\sup\left\{\left|S_n\varphi(x)-S_n\varphi(y)\right|:x,y\in[w], w\in\D_n\right\}
    \end{align*}
    where $\D_n=\D\cap\L_n$. 
    A function $\varphi\in C(\Sigma)$ has the {\it Bowen property on $\D\subset\L$} if 
    $V(\D,\varphi)\coloneq\sup_{n\in\N}V_n(\D,\v)<\infty$. 
    Write $V_n(\v)\ceq V_n(\L,\v)$ and $V(\v)\ceq V(\L,\varphi)$. 
    If $V(\v)<\infty$, we simply say that $\varphi$ has the Bowen property. We denote by $\Bow(\D)$ the set of functions with the Bowen property on $\D$. 
\end{defi}
Note that, by the continuity of $\v$, we have
$\lim_{n\to\infty}V_n(\v)/n=0$.
\begin{defi}
    A collection $\D\subset\L$ has the {\it (W)-specification property with gap size $R\in\N_0$} if for any $u,w\in\D$, there exists $v\in\L$ with $|v|\le R$ such that $uvw\in\D$.
    Furthermore, $\D$ has the {\it (S)-specification property with gap size $R$} if it has the (W)-specification property and the connecting word $v\in\L$ can always be chosen to satisfy $|v|=R$.
\end{defi}

\begin{defi}\label{defweakGibbs}
    An invariant probability measure $\nu$ on $\Sigma$ is a {\it weak Gibbs measure for $\psi\in C(\Sigma)$}, if for any $\delta>0$ there exists $N_\delta\in\N$ such that for $m\ge N_\delta$,
    \begin{align}\label{weakGibbs}
    \sup_{x\in\Sigma}\left|\frac{1}{m}\log\nu([x_0\cdots x_{m-1}])-\frac{1}{m}S_m\psi(x)\right|\le\delta.
    \end{align}
\end{defi}
\begin{remark}
    If $\psi=\varphi-P(\varphi)$ for some $\varphi\in C(\Sigma)$, then \eqref{weakGibbs} is equivalent to 
    \begin{align*}
        e^{-\delta m}\le\frac{\nu([x_0\cdots x_{m-1}])}{\exp(-mP(\varphi)+S_m\varphi(x))}\le e^{\delta m}
    \end{align*}
for every $x\in\Sigma$ and $m\ge N_\delta$.
\end{remark}

\subsection{Main results in general setting}
In our main result in the general setting, we assume the following: Let $\Si\subset\A^\Z$ be a shift space and $\v\in C(\Si)$. Suppose that there exist $\Cp,\G,\Cs\subset\L$ such that

\begin{enumerate}[label={[\textbf{A\arabic*}]}]
    \item for any word $w\in\L$, there exist $(u^p,v,u^s)\in\Cp\times\G\times\Cs$ with $w=u^pvu^s$;\label{Assdecom}
    \item $\G$ has the (W)-specification with gap size $R$;\label{AssWSP}
    \item $\v$ has the Bowen property on $\G$;\label{AssBowG}
    \item $P(\Cp\cup\Cs,\varphi)<P(\varphi)$.\label{Asspregap}
\end{enumerate}
For $w\in\L$ we define
\begin{align}\label{t(w)}
    t(w)\ceq\min\{|w'|-|w|:w\;\text{is a subword of}\;w'\in\G\},
\end{align}
where $\min\emptyset=\infty$. 
For $n\in\N$ define
\begin{align*}
    t_n\ceq\sup\{t(w):w\in\L, |w|\le n\}\in[0,\infty].
\end{align*}
Also we define 
\begin{align}\label{z(w)}
    z^p(w)\ceq\sup\{n\in\N:\text{If $vw\in\L_{n+|w|}$, then $v\in\Cp\cup\Cs$}\}\cup\{0\},\notag\\
    z^s(w)\ceq\sup\{n\in\N:\text{If $wv\in\L_{n+|w|}$, then $v\in\Cp\cup\Cs$}\}\cup\{0\}
\end{align}
and $z(w)\ceq\max\{z^p(w),z^s(w)\}\in[0,\infty]$. 
Furthermore, we define $z_n\ceq\max\{z(w):w\in\L,|w|\le n\}$. 
Our first main result is the following:
\begin{mainthm}\label{mainweak}
   Let $\Si\subset\A^\Z$ be a shift space and $\v\in C(\Si)$. 
   Suppose that there exist $\Cp,\G,\Cs\subset\L$ with \ref{Assdecom}-\ref{Asspregap}.
   Then $\v$ has a unique equilibrium state $\mu_\v$. 
   Furthermore, the following are true. 
    \begin{enumerate}
        \item If $\lim_{n\to\infty}t_n/n=0$, then $\mu_\v$ is a weak Gibbs measure for $\varphi-P(\varphi)$;
        \item If there exists $w\in\L$ with $t(w)=\infty$, then $\mu_\v$ is not a weak Gibbs measure for $\v-P(\v)$;
        \item If $\limsup_{n\to\infty}z_n/n>0$, then $\mu_\v$ is not a weak Gibbs measure for $\varphi-P(\varphi)$.
    \end{enumerate} 
\end{mainthm}

\begin{remark}
    Even if \ref{Assdecom}\;fails, the conclusion of Theorem~\ref{mainweak} still holds by replacing \ref{Asspregap} with the following condition:
\begin{enumerate}[label={[\textbf{A\arabic*'}]},start=4]
    \item $P(\Cp\cup\Cs\cup(\L\setminus\Cp\G\Cs),\v)<P(\v)$, where $\Cp\G\Cs=\{uvw\in\L:(u,v,w)\in\Cp\times\G\times\Cs\}$.
\end{enumerate}
However, since all examples in this paper satisfy \ref{Assdecom}, we assume \ref{Assdecom} throughout.
\end{remark}

\section{$\SS$-graph shifts}
\subsection{$\SS$-graph shifts}
We first recall the definition of $S$-gap shifts, which were introduced by Lind and Marcus \cite{LM95}.
Let $S\subset\N_0$ be a nonempty set.
The $S$-gap shift $\Si(S)$ is defined as the closure in $\{0,1\}^{\Z}$ with the product topology of the set of bi-infinite sequences 
in which infinitely many $1$'s occur in both directions 
and the number of $0$'s between any two consecutive 
$1$'s belongs to $S$.

As a generalization of $S$-gap shifts, Dillon 
introduced the notion of $\SS$-graph shifts \cite{Dil22}.
We give their definition below and refer the reader to 
\cite{Dil22} for more details on their properties.

\begin{defi}
Let $G=(\V,\E)$ be a directed graph, where $\V=\V(G)$ and $\E=\E(G)$ are finite sets of vertices and edges, respectively, with $\E$ containing no self-loops. 
Let $S_a\subset\N$ be nonempty for each $a\in\V$ and let $\SS=(S_a)_{a\in\V}$. 
We define an {\it $\SS$-graph shift $\Si(G,\SS)$} as the closure of the set
\begin{align}\label{Sgraph}
    \{\cdots a_{-1}^{n_{-1}}a_{0}^{n_{0}}a_{1}^{n_{1}}\cdots:a_i\in\V, n_i\in S_{a_i}\;\text{and}\;(a_i,a_{i+1})\in\E \;\text{for all}\;i\in\Z\},
\end{align}
where $(b,c)$ denotes an edge from $b$ to $c$.
\end{defi}

\begin{remark}
    Let $G=(\V,\E)$ be the directed graph with
    $\V=\{0,1\}$ and $\E=\{(0,1),(1,0)\}$.
    If $S\neq\{0\}$, then the $S$-gap shift $\Si(S)$ coincides with the $\SS$-graph shift $\Si(G,\SS)$, where
    \begin{align*}
        \SS=(S_0,S_1)=
        \begin{cases}
            (S,\{1\}) & \text{if } 0\notin S,\\
            (S\setminus\{0\},\N) & \text{if } 0\in S.
        \end{cases}
    \end{align*}
\end{remark}

If $G$ is a directed cycle, then $\Si(G,\SS)$ is called an $\SS$-limited shift (see \cite{MS18,Dil22}). 
Let $\L$ be the language of $\Si(G,\SS)$.
In \cite{Dil22}, Dillon introduced the decomposition $\L$ as $\L=\Cp\G\Cs$ as follows: we define $\Cp,\G,\Cs\subset\L$ by
\begin{align*}
    \G\ceq\{a_1^{n_{1}}a_2^{n_{2}}\cdots a_k^{n_{k}}:a_i\in\V, n_i\in S_{a_i}\;\text{and}\;(a_i,a_{i+1})\in\E\}
\end{align*}
and 
\begin{align*}
    \Cp=\Cs\ceq\bigcup_{a\in\V}\{a^n\in\L:n\in\N_0\}.
\end{align*}
It is easy to show that if $G$ is irreducible, then $\G$ has the (W)-specification property. 
Furthermore, we have $h(\Cp\cup\Cs)=0$, where $h(\mathcal{C})=\limsup_{n\to\infty}\frac{1}{n}\log\sharp\mathcal{C}_n$ (see \cite{Dil22}). 
For each $a\in\V$ we write
$S_a=\{s_{a,i}:i=1,2,\cdots\}$, where $s_{a,i}<s_{a,i+1}$. 
The following result is obtained by applying Theorem~\ref{mainweak} to $\SS$-graph shifts. The details are given later.
\begin{mainthm}\label{mainS}
    Suppose that a graph $G$ is irreducible. Let $\v$ be a continuous function on the $\SS$-graph shift $\Si(G,\SS)$ with the Bowen property. Then the following are true:
    \begin{enumerate}
        \item There exists a unique equilibrium state $\mu_\v$ for $\v$.
        \item $\mu_\v$ is a weak Gibbs measure for $\v-P(\v)$ if and only if 
    \begin{align}
        \max_{a\in\V}\lim_{i\to\infty}\frac{s_{a,i+1}-s_{a,i}}{s_{a,i}}=0,
    \end{align}
    where we set $s_{a,i}:=\max S_a$ for $i\ge\sharp S_a$ if $S_a$ is finite.
    \end{enumerate} 
\end{mainthm}

\begin{cor}
    Let $S=\{s_i\}\subset\N_0$, where $s_1<s_2<\cdots$, and let $\Si(S)$ be a S-gap shift. 
    Suppose $S\neq\{0\}$. 
    Then the unique equilibrium state $\mu_\v$ for $\v\in\Bow(\Si(S))$ is a weak Gibbs measure for $\v-P(\v)$ if and only if 
    \begin{align*}
        \lim_{i\to\infty}\frac{s_{i+1}-s_i}{s_i}=0,
    \end{align*}
    where we set $s_i\ceq\max S$ for $i\ge\sharp S$ if $S$ is a finite set.
\end{cor}

It is already known that every potential with the Bowen property on an $S$-gap shift has a unique equilibrium state (see \cite{CTY17}). Our contribution here is to provide a necessary and sufficient condition for this unique equilibrium state to be a weak Gibbs measure.

\section{Proof of main result in general setting}
\subsection{Upper and lower bounds}
In this section, we prove the theorem in the general setting. 
Throughout this section, we suppose the assumptions of Theorem~\ref{mainweak}. 
The following Lemma~\ref{Cl4.5} and Proposition~\ref{upper} were proved by Climenhaga \cite{Cli18}. 
Although \cite[Theorem~1.1]{Cli18} requires stronger assumptions than ours, these proofs rely only on our assumptions (see Lemma~4.5, Proposition~4.6 and marginal note $27$ in \cite{Cli18}).
\begin{lem}[{\cite[Lemma~4.5]{Cli18}}]\label{Cl4.5}
    The following holds:
    \begin{enumerate}
        \item There exists $C_1=C_1(\v)>0$ such that for all $n\in\N$ we have
    \begin{align*}
        e^{nP(\v)}\le\La_n(\L,\v)\le C_1e^{nP(\v)}.
    \end{align*}
        \item There exist $N,n_0\in\N$ and $C_2=C_2(\v)$ such that for every $n\ge n_0$ there exists $j\in(n-N,n]$ with
    \begin{align*}
        \La_j(\G,\v)\ge C_2e^{jP(\v)}.
    \end{align*}
    \end{enumerate}
\end{lem}

For $w=w_1\cdots w_n\in\L_n$ and
$1\le i\le j\le n$, we write
$w_{[i,j]}\ceq w_i\cdots w_j$ and $w_{[i,j+1)}\ceq w_{[i,j]}$.
For $v\in\L_m$ and $1\le i\le n-m$ we define
\begin{align*}
    \H_n(v, i)\ceq\{w\in\L_n: w_{[i, i+m)}=v\}.
\end{align*}

\begin{prop}[{\cite[Proposition~4.6]{Cli18}}]\label{upper}
    There exists $C_3=C_3(\v)>0$ such that for any $1\le i\le i+m\le n$ and $v\in\L_m$, the following inequality holds:
    \begin{align*}
        \La_n(\H_n(v,i),\v)\le C_3e^{(n-m)P(\v)}\exp\v_m(v).
    \end{align*}
\end{prop}

\begin{prop}\label{lower}
    Let $n_0$ be as in Lemma~\ref{Cl4.5}~(ii). 
    Then there exists $C_4=C_4(\v)>0$ such that for $\D\subset\L$, $v\in\D_m$ with $t(v)<\infty$ and $i,n\in\N$ with $t(v)+n_0+R<i<n-m-n_0-t(v)-R$, we have
    \begin{align*}
        \La_n(\H_n(v,i),\v)\ge C_4e^{-V_m(\D, \v)}e^{-t(v)\|\v\|}e^{(n-m-t(v))P(\v)}\exp\v_m(v).
    \end{align*}
\end{prop}

\begin{proof}
    By the definition of $t(v)$, there exist $v^1,v^2\in\L$ such that $v^1vv^2\in\G$ and $t(v)=|v^1|+|v^2|$. 
    Define $\ell_1\ceq i-|v^1|-R-1$, $\ell_2\ceq n-i-m-|v^2|-R+1$. 
    By $\ell_1,\ell_2\ge n_0$ and Lemma~\ref{Cl4.5}~(ii), for $k=1,2$ there exists $j_k\in(\ell_k-N,\ell_k]$ with 
    \begin{align}\label{j_i}
        \Lambda_{j_k}(\G,\v)\ge C_2e^{j_kP(\v)},
    \end{align}
    where $N$ and $C_2$ are as in Lemma~\ref{Cl4.5}. 
    
    By \ref{AssWSP}, for any $w^1\in\G_{j_1}$ and $w^2\in\G_{j_2}$ there exists $u^1,u^2\in\L$ with $|u^1|,|u^2|\le R$ such that $\pi(w^1,w^2)\ceq w^1u^1v^1vv^2u^2w^2\in\L$. 
    Note that $n-2N-2R<|\pi(w^1,w^2)|\le n$. 
    By connecting appropriate words to both ends, we can find $\tau(w^1,w^2)\in \H_n(v,i)$ with $\tau(w^1,w^2)_{[K,K+|\pi(w^1,w^2)|)}=\pi(w^1,w^2)$ for $K=i-j_1-|u^1|-|v^1|$. 
    Furthermore, the map $(w^1,w^2)\mapsto\tau(w^1,w^2)$ is at most $(R+1)^2$-to-one since $|u^1|,|u^2|\in\{0,\cdots,R\}$.

    Using the Bowen property on $\G$, we have
    \begin{align*}
        &\v_n(\tau(w^1,w^2))\\
        &\ge\v_{j_1}(w^1)+\v_{j_2}(w^2)+\v_{m+t(v)}(v^1vv^2)-3V(\G,\v)-2(N+R)\|\v\|\\
        &\ge\v_{j_1}(w^1)+\v_{j_2}(w^2)+\v_{m}(v)-3V(\G,\v)-V_m(\D,\v)-2(N+R)\|\v\|-t(v)\|\v\|.
    \end{align*}
    Therefore, 
    \begin{align*}
        &\La_n(\H_n(v,i),\v)\\
        &\ge (R+1)^{-2}\sum_{(w^1,w^2)\in\G_{j_1}\times\G_{j_2}}\exp\v_n(\tau(w^1,w^2))\\
        &\ge (R+1)^{-2}e^{-(3V(\G,\v)+V_m(\D,\v)+2(N+R)\|\v\|)}e^{-t(v)\|\v\|}\La_{j_1}(\G,\v)\La_{j_2}(\G,\v)\exp\v_m(v). 
    \end{align*}
    By \eqref{j_i}, we obtain
    \begin{align*}
        \La_n(\H_n(v,i),\v)
        \ge He^{-V_m(\D,\v)}e^{-t(v)\|\v\|}e^{(j_1+j_2)P(\v)}\exp\v_m(v). 
    \end{align*}
    for some $H>0$. 
    Note that $n-m-t(v)-2N-2R<j_1+j_2\le n-m-t(v)-2R$ since $\ell_1+\ell_2=n-m-t(v)-2R$. 
    Consequently, 
    \begin{align*}
        \La_n(\H_n(v,i),\v)
        \ge He^{-(2RP(\v)+2NP(\v)^+)}e^{-V_m(\D,\v)}e^{-t(v)\|\v\|}e^{(n-m-t(v))P(\v)}\exp\v_m(v),
    \end{align*}
    where $P(\v)^+=\max\{P(\v), 0\}$.
\end{proof}

For each $w\in\L$ let $x(w)\in[w]$ be such that $S_{|w|}\v(x(w))=\v_{|w|}(w)$. 
We define 
\begin{align}\label{seqmeas}
    \nu_n=\frac{1}{\Lambda_n(\L,\v)}\sum_{w\in\L_n}\exp\v_n(w)\delta_{x(w)},\;\mu_n=\frac{1}{n}\sum_{j=0}^{n-1}\s^j_\ast\nu_n,
\end{align}
where $\delta_y$ is the point mass at $y\in\Si$. 
By \cite[Theorem~9.10]{Wal82}, every weak$^\ast$ limit point of $\{\mu_n\}$ is an equilibrium state for $\v$. 
Let $\mu$ be a weak$^\ast$ limit point of $\{\mu_n\}$. 
\begin{prop}\label{measbounds}
    We have the following:
    \begin{enumerate}
        \item There exists $C=C(\v)$ such that for any $v\in\L_m$, 
        $$\mu([v])\le Ce^{-mP(\v)}\exp \v_m(v).$$
        \item There exists $C'=C'(\v)$ such that  $$\mu([v])\ge C'e^{-V_m(\D, \v)}e^{-t(v)(\|\v\|+P(\v))}e^{-mP(\v)}\exp \v_m(v)$$
        for any $\D\subset\L$ and $v\in\D_m$ with $t(v)<\infty$.
    \end{enumerate}
\end{prop}

\begin{proof}
    It is sufficient to show the case when the length $m$ of a word is large enough. 
    Let $v\in\L_m$. 
    By the definition of $\nu_n$, we have 
    \begin{align}\label{nu_n}
        \nu_n(\s^{-(i-1)}[v])=\frac{\La_n(\H_n(v,i),\v)}{\Lambda_n(\L,\v)}
    \end{align}
    for $i$ and $n$ with $1\le i\le n-m$.
    Let $x\in[v]$. 
    
    (i) By Lemma~\ref{Cl4.5} and Proposition~\ref{upper}, we have 
    \begin{align*}
        \nu_n(\s^{-(i-1)}[v])
        \le\frac{C_3e^{(n-m)P(\v)}\exp\v_m(v)}{e^{nP(\v)}}
        =C_3e^{-mP(\v)}\exp\v_m(v).
    \end{align*}
    Therefore, 
    \begin{align*}
        \mu_n([v])
        \le C_3e^{-mP(\v)}\exp \v_m(v)+\frac{m}{n},
    \end{align*}
    which proves (i) by passing to the limit. 
    
    (ii) Suppose that $v\in\D_m$ and $t(v)<\infty$. 
    Lemma~\ref{Cl4.5}~(i), Proposition~\ref{lower} and \eqref{nu_n} imply
    \begin{align*}
        \nu_n(\s^{-(i-1)}[v])
        &\ge\frac{C_4e^{-V_m(\D,\v)}e^{-t(v)(\|\v\|+P(\v))}e^{(n-m)P(\v)}\exp\v_m(v)}{C_1e^{nP(\v)}}\\
        &= C_1^{-1}C_4e^{-V_m(\D,\v)}e^{-t(v)(\|\v\|+P(\v))}e^{-mP(\v)}\exp \v_m(v)
    \end{align*}
    for any $i\in[t(v)+n_0+R, n-m-n_0-t(v)-R)$.
    The result follows from \eqref{seqmeas} by taking the limit $n\to\infty$. 
\end{proof}

\subsection{Uniqueness of equilibrium state}
Using the previous propositions and lemmas, we can show the following theorem, which states the uniqueness of equilibrium state. 
This implies that the weak limit point $\mu$ of $\{\mu_n\}$ in \eqref{seqmeas} is a unique equilibrium state.
\begin{thm}\label{mainunique}
    Let $\Si$ be a shift space with language $\L$ and let $\v\in C(\Si)$. 
    Suppose that there exist $\Cp,\G,\Cs\subset\L$ with \ref{Assdecom}, \ref{AssWSP}, \ref{AssBowG} and \ref{Asspregap}. 
    Then there exists a unique equilibrium state $\mu_\v$ for $\varphi$. 
\end{thm}
Climenhaga and Day \cite{CD25} proved the uniqueness of an equilibrium state under \ref{Assdecom}, \ref{AssBowG}, \ref{Asspregap} and 
\begin{enumerate}[label={[\textbf{A\arabic*'}]},start=2]
    \item $\G$ has the (S)-specification property.\label{AssSSP}
\end{enumerate}
Theorem~\ref{mainunique} generalizes \cite[Theorem~2.7]{CD25} since \ref{AssWSP} is a weaker assumption than \ref{AssSSP}. 
Although their proof uses suspension flows, we give another proof that does not rely on this approach. 
We provide the proof of Theorem~\ref{mainunique} in Section~\ref{Sunique}.

\subsection{Proof of Theorem~\ref{mainweak}}
In this section, we prove Theorem~\ref{mainweak}. 
Suppose that there exist $\Cp,\G,\Cs\subset\L$ with \ref{Assdecom}-\ref{Asspregap}. 
Simply, we write $\mu_\v=\mu$. 
\begin{proof}[\bf Proof of Theorem~\ref{mainweak}~(i)]
    Since $\lim_nt_n/n=0$, we have $t_n<\infty$ for every $n\in\N$.
    Let $v\in\L_m$. 
    By Proposition~\ref{measbounds}, we have
    \begin{align*}
        C'e^{-V_m(\v)}e^{-t_m(\|\v\|+P(\v))}\le\frac{\mu([v])}{e^{-mP(\v)}\exp S_m\v(x)}\le Ce^{V_m(\v)}
    \end{align*}
    for any $x\in[v]$.
    If $\e>0$ and $m$ is large enough, then 
    $C'e^{-V_m(\v)}e^{-t_m(\|\v\|+P(\v))}\ge e^{-m\e}$ since $\lim_m V_m(\v)/m=0$ and $\lim_{m}t_m/m=0$. 
    Similarly, we have $Ce^{V_m(\v)}\le e^{m\e}$ for large enough $m\in\N$. 
    This means that $\mu$ is a weak Gibbs measure for $\v-P(\v)$.
\end{proof}

By the definition of weak Gibbs measures, if $\mu$ is a weak Gibbs measure for $\v-P(\v)$, then $\mu$ has full support. 
Therefore, the following proposition implies Theorem~\ref{mainweak}~(ii). 
\begin{prop}\label{fullsupport}
    $\mu$ has full support if and only if $t(w)<\infty$ for every $w\in\L$.
\end{prop}
\begin{proof}
    It follows immediately from Proposition~\ref{measbounds} that if $t(w)<\infty$ for every $w\in\L$, then $\mu$ has full support. 

    Suppose that $t(w)=\infty$ for some $w\in\L$. 
    Write $m=|w|$ and fix $n\in\mathbb N$. 
    Let $x\in\sigma^{-n}[w]$ and set $w^1\ceq x_0\cdots x_{n-1}$, $w^2\ceq x_{n+m}\cdots x_{2n+m-1}$.
    Then $x_0\cdots x_{2n+m-1}=w^1ww^2\in\L_{2n+m}$. 
    By \ref{Assdecom}, there exist $(u^p,v,u^s)\in\mathcal C^p\times\mathcal G\times\mathcal C^s$ with $w^1ww^2=u^pvu^s$.
    If $|u^p|\le n$ and $|u^s|\le n$, then $w$ is a subword of $v\in\mathcal G$, which contradicts $t(w)=\infty$.
    Hence $|u^p|>n$ or $|u^s|>n$. 
    Since $x\in[u^p]\cap\sigma^{-(2n+m-|u^s|)}[u^s]$,
    we have
    $$
    \sigma^{-n}[w]\subset\bigcup_{n<k\le 2n+m}\left(\bigcup_{u\in\mathcal C^p_k}[u]\cup\bigcup_{u'\in\mathcal C^s_k}\sigma^{-(2n+m-k)}[u']\right).
    $$
    Since $\mu$ is $\sigma$-invariant, we have
    $$
    \mu([w])=\mu(\s^{-n}[w])\le\sum_{k>n}\left(\sum_{u\in\mathcal C^p_k}\mu([u])+\sum_{u'\in\mathcal C^s_k}\mu([u'])\right)
    $$
    Furthermore, Proposition~\ref{measbounds} implies that
    $$
    \mu([w])\le 2C\sum_{k>n}e^{-kP(\varphi)}\Lambda_k(\mathcal C^p\cup\mathcal C^s,\varphi).
    $$
    By \ref{Asspregap}, there exist $\e>0$ such that $\Lambda_k(\mathcal C^p\cup\mathcal C^s,\varphi)\le e^{k(P(\varphi)-\e)}$ for sufficiently large $k\in\N$. 
    Therefore, $\mu([w])\le2C\sum_{k>n}e^{-k\e}$ for any sufficiently large $n$. 
    Letting $n\to\infty$ gives $\mu([w])=0$.
\end{proof}

To prove Theorem~\ref{mainweak}~(iii), we first show the following lemma.
\begin{lem}\label{z(w)infinite}
    If $z(w)=\infty$, then $\mu([w])=0$. 
\end{lem}
\begin{proof}
    Suppose that there exists $w\in\L$ with $z^s(w)=\infty$. 
    Then there exists an increasing sequence $\{n_k\}\subset\N$ such that any $v\in\L_{n_k}$ with $wv\in\L$ belongs to $\Cp\cup\Cs$. 
    Let $|w|=m$. 
    By Proposition~\ref{measbounds}, we have
    \begin{align*}
        \mu([w])
        =\sum_{\substack{v\in(\Cp\cup\Cs)_{n_k}\\ :wv\in\L}}\mu([wv])
        \le Ce^{-(m+n_k)P(\v)}\exp \v_m(w)\La_{n_k}(\Cp\cup\Cs,\v). 
    \end{align*}
    By \ref{Asspregap}, there exists $\e>0$ such that $\La_{n_k}(\Cp\cup\Cs,\v)<e^{n_kP(\v)-n_k\e}$ for sufficiently large $n_k$. 
    Therefore, 
    \begin{align*}
        \mu([w])<Ce^{-n_k\e}e^{-mP(\v)}\exp\v_m(w). 
    \end{align*}
    Letting $k\to\infty$, we obtain $\mu([w])=0$. 
    By a similar argument, we obtain $\mu([w])=0$ if $z^p(w)=\infty$.
\end{proof}
\color{black}
\begin{proof}[\bf Proof of Theorem~\ref{mainweak}~(iii)]
    If there exists $w\in\L$ with $z(w)=\infty$, then $\mu([w])=0$ by Lemma~\ref{z(w)infinite}. 
    Thus, $\mu$ does not have full support, which implies that it is not a weak Gibbs measure for $\v-P(\v)$. 

    Suppose that $z(w)<\infty$ for every $w\in\L$.
    \color{black}
    Since $\limsup z_n/n>0$, there exists $\{m_i\}_{i\in\N}$ and $\{v^i\}_{i\in\N}\subset\L$ with $|v^i|=m_i$ such that $z(v^i)=z_{m_i}$ and 
    \begin{align}\label{limit}
    \lim_{i\to\infty}\frac{z(v^i)}{m_i}=\lim_{i\to\infty}\frac{z_{m_i}}{m_i}>0.
    \end{align}
    Suppose that $z(v^i)=z^s(v^i)$. 
    Then 
    \begin{align*}
        \mu([v^i])=\sum_{{\substack{u\in(\Cp\cup\Cs)_{z_{m_i}}:\\ v^iu\in\L}}}\mu([v^iu])
    \end{align*}
    By Proposition~\ref{measbounds}, we have 
    \begin{align*}
        \mu([v^i])
        \le \sum_{{\substack{u\in(\Cp\cup\Cs)_{z_{m_i}}\\ : v^iu\in\L}}}Ce^{-(m_i+z_{m_i})P(\v)}\exp\v_{m_i+z_{m_i}}(v^iu). 
    \end{align*}
    Since $\v_{m_i+z_{m_i}}(v^iu)\le\v_{m_i}(v^i)+\v_{z_{m_i}}(u)$, we obtain 
    \begin{align*}
        \mu([v^i])\le Ce^{-(m_i+z_{m_i})P(\v)}\exp\v_{m_i}(v^i)\La_{z_{m_i}}(\Cp\cup\Cs,\v). 
    \end{align*}
    Hence
    \begin{align}\label{ine}
        \frac{1}{m_i}&\left(\log\mu([v^i])-\v_{m_i}(v^i)+m_iP(\v)\right)\notag\\
        &\le\frac{1}{m_i}\left(\log\La_{z_{m_i}}(\Cp\cup\Cs,\v)-z_{m_i}P(\v)\right)+\frac{\log C}{m_i}
    \end{align}
    A similar argument applies when $z(v^i)=z^p(v^i)$, yielding the same inequality \eqref{ine}.

    By \ref{Asspregap}, we obtain $z_{m_i}P(\v)-\log\Lambda_{z_{m_i}}(\Cp\cup\Cs,\v)>z_{m_i}\varepsilon$ for some $\varepsilon>0$ and sufficiently large $z_{m_i}$. 
    Consequently, we see that
    \begin{align*}
        \frac{1}{m_i}\left(\log\mu([v^i])-\v_{m_i}(v^i)+m_iP(\v)\right)<-\frac{z_{m_i}\e}{m_i}+\frac{\log C}{m_i}
    \end{align*}
    by \eqref{ine}. 
    Therefore, 
    \begin{align*}
        \frac{1}{m_i}\left(\log\mu([v^i])-S_{m_i}\v(x)+m_iP(\v)\right)<-\frac{z_{m_i}\e}{m_i}+\frac{V_{m_i}(\v)+\log C}{m_i}
    \end{align*}
    As $i\to\infty$, the right-hand side converges to a negative value or to $-\infty$ by \eqref{limit} and $\lim_mV_m(\v)/m=0$. This means that $\mu$ is not a weak Gibbs measure for $\varphi-P(\varphi)$.
    \end{proof}

\section{Proof of Theorem~\ref{mainS}}
\subsection{Pressure gap for $\SS$-graph shifts}
In this section, we show that if $G$ is irreducible, then the $\SS$-graph shift $\Si(G,\SS)$ satisfies \ref{Asspregap} for $\v$ with the Bowen property. 
For simplicity, we write $\Si=\Si(G,\SS)$.
Throughout this section, we assume that the graph $G$ is irreducible and $\v\in\Bow(\L)$.

If $S_a$ is finite for every $a\in \V$, then $\L$ has the (W)-specification property by \cite[Proposition~4]{Dil22}. 
Taking $\G=\L$ and $\Cp=\Cs=\{\emptyset\}$, where $\emptyset$ is an empty word, we have $t(w)=0$ for any $w\in\L$. 
Thus, we obtain the conclusion by Theorem~\ref{mainweak}. 
Therefore, throughout this section, we assume that there exists $a\in\V$ such that $\sharp S_a=\infty$.  

\begin{lem}\label{v(a)}
    If $S_a$ is infinite, then $P(\v)>\v(a^\infty)$, where $a^\infty=(\cdots,a,a,\cdots)$.
\end{lem} 
To prove this lemma, we use an idea from the proof of \cite[Lemma~5.2]{CTY17}, but modify the argument at several points.
\begin{proof}
    Let $(a,b_1,b_2,\cdots,b_m,a)$ be a path in $G$. 
    We set $i_j=s_{b_j,1}$, $v\ceq b_1^{i_1}b_2^{i_2}\cdots b_m^{i_m}$ and $K\ceq|v|=\sum_{j=1}^mi_j$. 
    Then $a^nva^m\in\L$ for any $n,m\in\N_0$.
    If $x\in[a^{n-K}v]$, then $|S_{n-K}\v(x)-(n-K)\v(a^\infty)|\le V(\v)$ since $x,a^\infty\in[a^{n-K}]$ and $\v\in\Bow(\L)$. Therefore, 
    \begin{align}\label{a}
        S_n\v(x)
        &=n\v(a^\infty)+S_{n-K}\v(x)-(n-K)\v(a^\infty)+S_K\v(\s^{n-K}x)-K\v(a^\infty)\notag\\
        &\ge n\v(a^\infty)-V(\v)+K\inf\v-K\v(a^\infty)=n\v(a^\infty)-V'
    \end{align}
    where we set $V'=V(\v)-K\inf\v+K\v(a^\infty)$.

    For large enough $k$ and a permutation $\pi$ of $\{1,\cdots,k\}$, we define 
    $$w_\pi\ceq a^{\ell_{\pi(1)}}va^{\ell_{\pi(2)}}v\cdots a^{\ell_{\pi(k)}}v,$$
    where $\ell_1,\ell_2,\cdots,\ell_k\in S_a$ are distinct.
    Then $|w_\pi|=\sum_{j=1}^k\ell_j+kK=\colon N$. 
    If $y\in[w_\pi]$, then 
    \begin{align}\label{b}
        S_N\v(y)
        &=S_{\ell_{\pi(1)}+K}\v(y)+\sum_{j=2}^kS_{\ell_{\pi(j)}+K}\v(\s^{\sum_{j'=1}^{j-1}(\ell_{\pi(j')}+K)}y)\notag\\
        &\ge\sum_{j=1}^k\left((\ell_{\pi(j)}+K)\v(a^\infty)-V'\right)=N\v(a^\infty)-kV'
    \end{align}
    by \eqref{a}. 
    
    Let $\vec{\pi}=(\pi_1,\cdots,\pi_p)$ be a sequence of permutations of $\{1,\cdots,k\}$ and let $u_{\vec{\pi}}\ceq w_{\pi_1}\cdots w_{\pi_p}$. 
    For each $\vec{\pi}$, choose $z_{\vec{\pi}}\in[u_{\vec{\pi}}]$. 
    Then
    \begin{align*}
        \Lambda_{pN}(\L,\v)
        &\ge\sum_{\vec{\pi}}\exp S_{pN}\v(z_{\vec{\pi}})\\
        &\ge\sum_{\vec{\pi}}\exp\sum_{j=1}^p(N\v(a^\infty)-kV')\\
        &=\sum_{\vec{\pi}}\exp(pN\v(a^\infty)-pkV')=(k!)^p\exp(pN\v(a^\infty)-pkV')
    \end{align*}
    by \eqref{b}. 
    Therefore, 
    $$\frac{1}{pN}\log\Lambda_{pN}(\L,\v)\ge\v(a^\infty)+\frac{\log(k!)-kV'}{N}$$
    and thus
    $$P(\v)\ge\v(a^\infty)+\frac{\log(k!)-kV'}{N}.$$
    Since $\log(k!)\ge k\log k-k-1$ (see (7.3) in \cite{CTY17}), the desired result follows by taking $k$ sufficiently large.
\end{proof}

\begin{prop}
    We have $P(\Cp\cup\Cs,\v)<P(\v)$. 
\end{prop}
\begin{proof}
    By $\v\in\Bow(\L)$, we have
    \begin{align*}
        \Lambda_n(\Cp\cup\Cs,\v)
        &=\sum_{\substack{a\in\V:\\ \sharp S_a=\infty}}\exp\v_n(a^n)\\
        &\le e^{V(\v)}\sum_{\substack{a\in\V:\\ \sharp S_a=\infty}}\exp n\v(a^\infty)
        \le \sharp\V e^{V(\v)}\exp n\max_{\substack{a\in\V:\\ \sharp S_a=\infty}}\v(a^\infty)
    \end{align*}
    for sufficiently large $n\in\N$. 
    Therefore, 
    \begin{align*}
        \frac{1}{n}\log\Lambda_n(\Cp\cup\Cs,\v)\le\max_{\substack{a\in\V:\\ \sharp S_a=\infty}}\v(a^\infty)+\frac{\log\sharp \V+V(\v)}{n}
    \end{align*}
    and thus 
    $$P(\Cp\cup\Cs,\v)\le\max_{\substack{a\in\V:\\ \sharp S_a=\infty}}\v(a^\infty)$$
    by taking the limit as $n\to\infty$. 
    By Lemma~\ref{v(a)}, we conclude $P(\Cp\cup\Cs,\v)<P(\v)$. 
\end{proof}

\subsection{Estimating $t_n$ and $z_n$} 
In this section, we characterize when $t_n/n\to0$ and $z_n/n\to0$ in terms of the sets $S_a$ for $\SS$-graph shifts.
Theorem~\ref{mainS} follows from Theorem~\ref{mainweak} and the following proposition. 

\begin{prop}\label{tzS}
    The following are equivalent:
    \begin{enumerate}
        \item $\max\limits_{a\in\V}\lim\limits_{i\to\infty}\dfrac{s_{a,i+1}-s_{a,i}}{s_{a,i}}=0$.
        \item $\lim\limits_{i\to\infty}\max\limits_{a\in\V}\dfrac{s_{a,i+1}-s_{a,i}}{s_{a,i}}=0$. 
        \item $\lim\limits_{n\to\infty}\dfrac{t_n}{n}=0$. 
        \item $\lim\limits_{n\to\infty}\dfrac{z_n}{n}=0$.
    \end{enumerate}
\end{prop}
\begin{proof}
(i)$\Longleftrightarrow$(ii). 
Since $\sharp\V<\infty$, it is clear that (i) is equivalent to (ii). 

(ii)$\Longrightarrow$(iii). 
Every $w\in\G$ satisfies $t(w)=0$, so we estimate $t(w)$ for $w\in\L\setminus\G$. 
Write $w=a_1^{m_1}\cdots a_k^{m_k}$ with $a_j\neq a_{j+1}$ and $m_j\in\N$ for any $j$. 
Then $m_j\in S_{a_j}$ for $2\le j\le k-1$, and $m_1\notin S_{a_1}$ or $m_k\notin S_{a_k}$ since $w\notin\G$. 
Define 
\begin{align}\label{l}
    \ell\ceq
    \begin{cases}
        \min\{i\in\N:i+m_1\in S_{a_1}\}&\text{if} \;m_1\notin S_{a_1},\\
        0&\text{if} \;m_1\in S_{a_1}
    \end{cases}
\end{align}
and 
\begin{align}\label{l'}
    \ell'\ceq
    \begin{cases}
        \min\{i\in\N:i+m_k\in S_{a_k}\}&\text{if} \;m_k\notin S_{a_k}\;\text{and}\;k>1,\\
        0&\text{if} \;m_k\in S_{a_k}\;\text{or}\;k=1.
    \end{cases}
\end{align}
Then
\begin{align*}
    a_1^{\ell}wa_k^{\ell'}
    &=
    \begin{cases}
        a_1^{m_1+\ell}a_2^{m_2}\cdots a_{k-1}^{m_{k-1}}a_k^{m_k+\ell'}&\text{if}\;k>1\\
        a_1^{m_1+\ell}&\text{if}\;k=1
    \end{cases}
\end{align*}
and hence $a_1^{\ell}wa_k^{\ell'}\in\G$ since $m_1+\ell\in S_{a_1}$ and $m_k+\ell'\in S_{a_k}$. 
Moreover, the minimalities of $\ell$ and $\ell'$ imply
\begin{align*}
    a_1^{j}wa_k^{j'}
    &=
    \begin{cases}
        a_1^{m_1+j}a_2^{m_2}\cdots a_{k-1}^{m_{k-1}}a_k^{m_k+j'}&\text{if}\;k>1\\
        a_1^{m_1+j}&\text{if}\;k=1
    \end{cases}\\
    &\notin\G
\end{align*}
for any $0\le j\le\ell, 0\le j'\le \ell'$ with $(j,j')\neq(\ell,\ell')$. 
Therefore, $t(w)=\ell+\ell'$. 

We next consider an upper bound on $t_n$. 
Suppose that $|w|\le n$. 
Let $s_{a_1,0}=0$ and let $s_{a_1,i}<m_1\le s_{a_1,i+1}$. 
By \eqref{l} and $s_{a_1,i}<m_1\le n$, we have
\begin{align}\label{lupper}
    \ell=s_{a_1,i+1}-m_1\le s_{a_1,i+1}-s_{a_1,i}+1\le\max\{s_{a_1,j+1}-s_{a_1,j}:s_{a_1,j}<n\}+1.
\end{align} 
Similarly, we have $\ell'\le \max\{s_{a_k,j+1}-s_{a_k,j}:s_{a_k,j}<n\}+1$. 
Therefore,
\begin{align*}
    t(w)=\ell+\ell'\le2\max_{a\in\V}\max\{s_{a,i+1}-s_{a,i}:s_{a,i}<n\}+2,
\end{align*}
and thus
\begin{align*}
    t_n\le2\max_{a\in\V}\max\{s_{a,i+1}-s_{a,i}:s_{a,i}<n\}+2. 
\end{align*}
Since 
\begin{align}\label{limsupS}
    \limsup_{n\to\infty}\max_{a\in\V}\frac{\max\{s_{a,i+1}-s_{a,i}:s_{a,i}<n\}}{n}=\limsup_{i\to\infty}\max_{a\in \V}\frac{s_{a,i+1}-s_{a,i}}{s_{a,i}}, 
\end{align}
the desired result follows.

(iii)$\Longrightarrow$(ii). 
If $s_{a,i}<n$ and $a^{s_{a,i}+1}\in\L$, which is a subword of $a^{s_{a,i+1}}\in\G$, then $t(a^{s_{a,i}+1})=s_{a,i+1}-s_{a,i}-1$. 
(This corresponds to the case $k=1$ and $m_1=s_{a_1,i}+1$ with $a=a_1$ in the computation above.)
Therefore, by $|a^{s_{a,i}+1}|\le n$ and the definition of $t_n$, 
\begin{align*}
    t_n\ge\max_{a\in \V}\max\{s_{a,i+1}-s_{a,i}:s_{a,i}<n\}-1.
\end{align*}
Using \eqref{limsupS}, we complete the proof. 

(ii)$\Longrightarrow$(iv). 
Let $w=a_1^{m_1}\cdots a_k^{m_k}\in\L$ with $|w|\le n$ and $a_j\neq a_{j+1}$ for every $j$. 
We define $\ell$ by \eqref{l}. 
Fix $b,c\in\V$ with $(c,b), (b,a_1)\in\E$. 
Since $m_1+\ell\in S_{a_1}$, we have $b^{s_{b,1}}a_1^\ell w\in\L$. 
Moreover, since $(c,b)\in\E$, for every $j\in\N$ there exists $u\in\L_j$ such that $u_{|u|}=c$ and $ub^{s_{b,1}}a_1^\ell w\in\L$. 
Since $ub^{s_{b,1}}a_1^\ell$ contains at least two distinct symbols, we have $ub^{s_{b,1}}a_1^\ell\notin\Cp\cup\Cs$. 
Therefore, $z^p(w)\le \ell+s_{b,1}$.  
Let $s_{a_1,i}<m_1\le s_{a_1,i+1}$. 
Using \eqref{lupper}, we have
\begin{align*}
    z^p(w)\le\max_{a\in \V}\max\{s_{a,i+1}-s_{a,i}:s_{a,i}<n\}+\max_{b\in \V}s_{b,1}+1.
\end{align*}
The same upper bound for $z^s(w)$ is obtained in a similar way. 
Therefore, 
\begin{align*}
    z_n\le\max_{a\in \V}\max\{s_{a,i+1}-s_{a,i}:s_{a,i}<n\}+\max_{b\in\V}s_{b,1}+1.
\end{align*}
Hence \eqref{limsupS} yields (iv).

(iv)$\Longrightarrow$(ii). 
Let $a\in\V$ and fix $b\in\V$ with $(a,b)\in\E$. 
Suppose $s_{a,i}<n-1$ and $s_{a,i}<s_{a,i+1}$. 
Let $w\ceq a^{s_{a,i}+1}b\in\L$. 
If $a^{|u|}\neq u\in\L $ with $|u|<s_{a,i+1}-s_{a,i}$, then $uw=u'a^{L+s_{a,i}+1}b$ for some $u'$ with $u'_{|u'|}\neq a$, where $L=|u|-|u'|<s_{a,i+1}-s_{a,i}-1$.
Since $L+s_{a,i}+1\notin S_a$, we have $uw\notin\L$. 
Therefore, if $u\in\L$ satisfies $|u|<s_{a,i+1}-s_{a,i}$ and $uw\in\L$, then $u=a^{|u|}\in\Cp$. 
This implies $z^p(w)\ge s_{a,i+1}-s_{a,i}-1$. 
Since $|w|\le n$, we obtain
$$z_n\ge z(w)\ge z^p(w)\ge s_{a,i+1}-s_{a,i}-1.$$
Hence
\begin{align*}
    z_n
    &\ge\max_{a\in\V}\max\{s_{a,i+1}-s_{a,i}:s_{a,i}<n-1\}-1.
\end{align*}
Consequently, the desired result follows from \eqref{limsupS}. 
\end{proof}

\section{Uniqueness of equilibrium state}\label{Sunique}
In this section, we prove the uniqueness of the equilibrium state for $\v$. 
The proof of uniqueness is inspired by ideas from Section~4 of \cite{Cli26}, where the uniqueness of the measure of maximal entropy is established under certain assumptions. 

In this section, assume that there exist $\Cp,\G,\Cs$ satisfying \ref{Assdecom}, \ref{AssWSP}, \ref{AssBowG} and \ref{Asspregap}. 
For $v\in\G_m$, since $t(v)=0$, Proposition~\ref{measbounds} implies
\begin{align}\label{GGibbs}
    C'e^{-mP(\v)}\exp\v_m(v)\le\mu([v])\le Ce^{-mP(\v)}\exp\v_m(v),
\end{align}
where $C'$ is replaced with $C'e^{-V(\G,\v)}$.

\subsection{Uniform lower bound}
We define a map $\Phi_{i,k}:\bigcup_{n\ge i+k}\L_n\to\L$ by
\begin{align*}
    \Phi_{i,k}(w)\ceq w_{i+1}\cdots w_{n-k}
\end{align*}
for $i,k\in\N_0$ and $w=w_1\cdots w_n\in\L_n$.

\begin{lem}\label{LaPhi}
    For every $\eta>0$ there exist $M,n_1\in\N$ and $K=K(\v,\eta,M)>0$ with the following: if $n\ge n_1$ and $\D\subset\L$ satisfy $\La_n(\D,\v)\ge\eta e^{nP(\v)}$, then there exist $i,k\in\{0,\cdots,M\}$ with
    \begin{align*}
        \La_{n-i-k}(\Phi_{i,k}(\D_n)\cap\G,\v)\ge Ke^{(n-i-k)P(\v)}.
    \end{align*}
\end{lem}

\begin{proof}
    Write $t\lor t'\ceq\max\{t,t'\}$. 
    For $M\in\N$ we define
    \begin{align}
        \G(M)\ceq\{uvw\in\L:(u,v,w)\in\Cp\times\G\times\Cs, |u|\lor|w|\le M\}. 
    \end{align}
    Then 
    \begin{align*}
        \G(M)^c
        &=\L\setminus\G(M)\\
        &\subset\{uvw\in\L:(u,v,w)\in\Cp\times\G\times\Cs, |u|\lor|w|>M\}. 
    \end{align*}
    Since $\v_n(uvw)\le\v_{|u|}(u)+\v_{|v|}(v)+\v_{|w|}(w)$ for $uvw\in\L_n$, we have 
    \begin{align*}
        \La_n(\D\cap\G(M)^c,\v)
        &\le\La_n(\G(M)^c,\v)\\
        &\le\sum_{i\lor k>M}\La_i(\Cp,\v)\La_{n-i-k}(\G,\v)\La_k(\Cs,\v).
    \end{align*}
    Lemma~\ref{Cl4.5}~(i) implies 
    \begin{align*}
        &\La_n(\D\cap\G(M)^c,\v)e^{-nP(\v)}
        \le C\sum_{i\lor k>M}\La_i(\Cp,\v)e^{-iP(\v)}\La_k(\Cs,\v)e^{-kP(\v)}.
    \end{align*}
    By \ref{Asspregap}, we have $\sum_{i\in\N}\La_i(\Cp,\v)e^{-iP(\v)}<\infty$ and $\sum_{k\in\N}\La_k(\Cs,\v)e^{-kP(\v)}<\infty$. 
    Therefore,  
    \begin{align}\label{GMc}
        \La_n(\D\cap\G(M)^c,\v)e^{-nP(\v)}\le \frac{\eta}{2}
    \end{align}
    for sufficiently large $M$ and every $n\in\N$. 

    If $(u,v,w)\in\Cp\times\G\times\Cs$ and $uvw\in\D_n$, then $u\in\Phi_{0,n-|u|}(\D_n)\cap\Cp, v\in\Phi_{|u|,|w|}(\D_n)\cap\G$ and $w\in\Phi_{n-|w|,0}(\D_n)\cap\Cs$.
    Therefore,
    \begin{align*}
        &\La_n(\D\cap\G(M),\v)\\
        &\le\sum_{i\lor k\le M}\La_{i}(\Phi_{0,n-i}(\D_n)\cap\Cp,\v)\La_{n-i-k}(\Phi_{i,k}(\D_n)\cap\G,\v)\La_{k}(\Phi_{n-k,0}(\D_n)\cap\Cs,\v).
    \end{align*}
    If we set $B_p\ceq\sup_m\La_m(\Cp,\v)e^{-mP(\v)}$ and $B_s\ceq\sup_m\La_m(\Cs,\v)e^{-mP(\v)}$, then $B_p,B_s\in(0,\infty)$ by \ref{Asspregap}, and thus
    \begin{align}\label{GM}
        \La_n(\D\cap\G(M),\v)
        \le(M+1)^2B_pB_s\La_{n-i-k}(\Phi_{i,k}(\D_n)\cap\G,\v)e^{(i+k)P(\v)}
    \end{align}
    for some $i,k\in\{0,\cdots,M\}$. 
    Consequently, by the assumption and \eqref{GMc}, we obtain
    \begin{align*}
        &\La_{n-i-k}(\Phi_{i,k}(\D_n)\cap\G,\v)\\
        &\ge ((M+1)^2B_pB_s)^{-1}e^{-(i+k)P(\v)}(\La_n(\D,\v)-\La_n(\D\cap\G(M)^c,\v))\\
        &\ge ((M+1)^2B_pB_s)^{-1}e^{-(i+k)P(\v)}(\eta e^{nP(\v)}-\frac{\eta}{2}e^{nP(\v)})\\
        &=\frac{\eta}{2(M+1)^2B_pB_s}e^{(n-i-k)P(\v)}
    \end{align*}
    for sufficiently large $M$ and $n$.
\end{proof}

For $\D\subset\L$ and for an invariant measure $\nu$, we write $\nu(\D_n)\ceq\nu\left(\bigcup_{w\in\D_n}[w]\right)$.
\begin{lem}\label{nulower}
   There exists $\eta'>0$ such that if $\nu$ is an equilibrium state for $\v$ and $\D\subset\L$ satisfies $\nu(\D_n)\ge\frac{1}{2}$ for some $n\in\N$, then $\La_n(\D,\v)\ge \eta'e^{nP(\v)}$.
\end{lem}
The proof of this lemma is essentially the same as that of \cite[Proposition~5.4]{CT13}, so we only provide a sketch.
\begin{proof}[\bf Sketch of proof]
    By the same argument as in the proof of \cite[Proposition~5.4]{CT13}, we have
    \begin{align*}
    nP(\v)\le\nu(\D_n)\log\La_n(\D,\v)+\nu(\D_n^c)\log\La_n(\D^c,\v)+H,
    \end{align*}
     where $\D_n^c=\D^c\cap\L_n$ and $H=\sup_{t\in[0,1]}(-t\log t-(1-t)\log(1-t))$. 
    Lemma~\ref{Cl4.5} implies $\La_n(\D^c,\v)\le\La_n(\L,\v)\le C_1e^{nP(\v)}$, and thus
    \begin{align*}
        \log\La_n(\D,\v)\ge nP(\v)-\log C_1-2H.
    \end{align*}
    This completes the proof.
\end{proof}

\begin{lem}\label{Cli26.4.5}
    Let $C'$ be as in \eqref{GGibbs} and let $M,n_1, K$ be as in Lemma~\ref{LaPhi} for $\eta=\eta'$, where $\eta'$ is as in Lemma~\ref{nulower}. 
    Let $\nu$ be an equilibrium state for $\v$. 
    If $n\ge n_1$ and $\D\subset\L$ satisfy $\nu(\D_n)\ge\frac{1}{2}$, then there exist $i,k\in\{0,\cdots,M\}$ such that $\mu(\Phi_{i,k}(\D_n)\cap\G)\ge C'K$. 
\end{lem}
\begin{proof}
    Since $\nu(\D_n)\ge\frac{1}{2}$, Lemma~\ref{nulower} implies $\La_n(\D,\v)\ge \eta'e^{nP(\v)}$. 
    Hence, by applying Lemma~\ref{LaPhi}, we obtain
    \begin{align*}
        \La_{n-i-k}(\Phi_{i,k}(\D_n)\cap\G,\v)\ge Ke^{(n-i-k)P(\v)}.
    \end{align*}
    Moreover, we have
    \begin{align*}
        \mu(\Phi_{i,k}(\D_n)\cap\G)
        &=\sum_{v\in\Phi_{i,k}(\D_n)\cap\G}\mu([v])\\
        &\ge C'e^{-(n-i-k)P(\v)}\La_{n-i-k}(\Phi_{i,k}(\D_n)\cap\G,\v)\ge C'K
    \end{align*}
    by using \eqref{GGibbs}. 
\end{proof}

\subsection{Ergodicity} 
In this section, we show that $\mu$ is ergodic. 
\begin{lem}\label{Cli26.4.2}
There exist an increasing sequence $\{j_m\}\subset\N$ and $E=E(\v)>0$ such that for every $m\in\N$ and $u,v\in\G$ we have
\begin{align*}
\sum_{k=0}^{2R}\mu([u]\cap\sigma^{-(j_m+|u|+k)}[v])\ge E\mu([u])\mu([v]).
\end{align*}
\end{lem}

\begin{proof}
    By Lemma~\ref{Cl4.5}~(ii), there exists an increasing sequence $\{j_m\}\subset\N$ such that 
    \begin{align}\label{er1}
        \La_{j_m}(\G,\v)\ge C_2e^{j_mP(\v)}
    \end{align}
    for every $m\in\N$. 
    Let $u,v\in\G$ and fix $m\in\N$.  
    Since $\G$ has (W)-specification, for every $w\in\G_{j_m}$ there exist $w^1,w^2\in\L$ with $|w^1|,|w^2|\le R$ such that $uw^1ww^2v\in\G$. 
    For each $w\in\G_{j_m}$ we fix such $w^1,w^2$ and let $\pi(w)\ceq uw^1ww^2v$. 
    For $\vec{r}=(r_1,r_2)\in\{0,\cdots,R\}^2$, we set
    \begin{align*}
        \D(\vec{r})\ceq\{w\in\G_{j_m}:|w^1|=r_1, |w^2|=r_2\}. 
    \end{align*}
    By $\G_{j_m}=\bigsqcup_{\vec{r}}\D(\vec{r})$ and \eqref{er1}, we have
    \begin{align}\label{er2}
        \sum_{w\in\D(\vec{r})}\exp\v_{j_m}(w)\ge(R+1)^{-2}\La_{j_m}(\G,\v)\ge C_2(R+1)^{-2}e^{j_mP(\v)}
    \end{align}
    for some $\vec{r}=(r_1,r_2)$ depending on $m$. Let $k_m=|u|+r_1+j_m+r_2$. 
    Then 
    \begin{align*}
        [u]\cap\sigma^{-k_m}[v]\supset\bigsqcup_{w\in\D(\vec{r})}[\pi(w)]
    \end{align*}
    and thus
    \begin{align*}
        \mu([u]\cap\sigma^{-k_m}[v])
        &\ge\sum_{w\in\D(\vec{r})}\mu([\pi(w)]).
    \end{align*}
    By \eqref{GGibbs}, we have
    \begin{align*}
        \mu([\pi(w)])\ge C'e^{-|\pi(w)|P(\v)}\exp\v_{|\pi(w)|}(\pi(w)).
    \end{align*}
    Furthermore, 
    \begin{align*}
        \v_{|\pi(w)|}(\pi(w))\ge\v_{|u|}(u)+\v_{j_m}(w)+\v_{|v|}(v)-3V(\G,\v)-2R\|\v\|
    \end{align*}
    by $\v\in\Bow(\G)$. 
    Therefore, 
    \begin{align*}
        &\mu([u]\cap\sigma^{-k_m}[v])\\
        &\ge\sum_{w\in\D(\vec{r})}C'e^{-|\pi(w)|P(\v)}\exp\v_{|\pi(w)|}(\pi(w))\\
        &\ge\sum_{w\in\D(\vec{r})}C'e^{-3V(\G,\v)-2R\|\v\|}e^{-|\pi(w)|P(\v)}\exp\v_{j_m}(w)\exp\v_{|u|}(u)\exp\v_{|v|}(v)\\
        &\ge C'C_2(R+1)^{-2}e^{-3V(\G,\v)-2R\|\v\|}e^{(j_m-|\pi(w)|)P(\v)}\exp\v_{|u|}(u)\exp\v_{|v|}(v)
    \end{align*}
    by \eqref{er2}. 
    Since $|u|+|v|+j_m\le|\pi(w)|\le|u|+|v|+j_m+2R$, we obtain 
    \begin{align*}
        \mu([u]\cap\sigma^{-k_m}[v])
        \ge E'e^{-(|u|+|v|)P(\v)}\exp\v_{|u|}(u)\exp\v_{|v|}(v)
    \end{align*}
    for some constant $E'>0$. 
    By $j_m+|u|\le k_m\le j_m+|u|+2R$ and \eqref{GGibbs}, we obtain 
    \begin{align*}
        \sum_{k=0}^{2R}\mu([u]\cap\sigma^{-(j_m+|u|+k)}[v])\ge\mu([u]\cap\sigma^{-k_m}[v])
        \ge E'C^{-2}\mu([u])\mu([v]).
    \end{align*}
\end{proof}
The following lemma, proved by Climenhaga, can be applied to any shift space over a finite alphabet.
\begin{lem}\cite[Lemma~4.6]{Cli26}\label{Cli26.4.6}
    Let $\nu$ and $\nu'$ be invariant probability measures on $\Si$ with $\nu\perp\nu'$. 
    For any $\zeta>0$ there exists $\U\subset\L$ and $n_2\in\N$ with the following:
    \begin{enumerate}
        \item $\nu(\U_n)\ge 1-\zeta$ for every $n\in \N$;
        \item $\nu'(\Phi_{i,k}(\U_n))\le\zeta$ for every $i,k\in\N_0$ and every $n\ge2(n_2+\max\{i,k\})$. 
    \end{enumerate}
\end{lem}

\begin{prop}
    $\mu$ is ergodic.
\end{prop}
\begin{proof}
    Suppose that $\mu$ is not ergodic. 
    Then there exists an invariant set $A\subset\Si$ with $0<\mu(A)<1$. 
    Let $\nu$ and $\nu'$ be the normalized restrictions of $\mu$ to $A$ and $A^c$, respectively. 
    Then $\nu$ and $\nu'$ are also equilibrium states for $\v$. 

    Let $E$ be as in Lemma~\ref{Cli26.4.2} and let $M,K$ be as in Lemma~\ref{Cli26.4.5}. 
    Let $\zeta<\min\{\frac{1}{2},(2R+1)^{-1}EC'^2K^2\}$. 
    By $\nu\perp\nu'$ and Lemma~\ref{Cli26.4.6}, there exist $\U,\U'\subset\L$ and $n_2\in\N$ satisfying the following:
    \begin{enumerate}
        \item[(i-1)] $\nu(\U_n)\ge 1-\zeta$ for every $n\in \N$;
        \item[(ii-1)] $\nu'(\Phi_{i,k}(\U_n))\le\zeta$ for every $i,k\in\N_0$ and every $n\ge2(n_2+\max\{i,k\})$; 
        \item[(i-2)] $\nu'(\U'_n)\ge 1-\zeta$ for every $n\in \N$;
        \item[(ii-2)] $\nu(\Phi_{i,k}(\U'_n))\le\zeta$ for every $i,k\in\N_0$ and every $n\ge2(n_2+\max\{i,k\})$. 
    \end{enumerate}
    Since $\nu$ and $\nu'$ are the equilibrium states for $\v$ and $\nu(\U_n)\ge\frac{1}{2}$, using Lemma~\ref{Cli26.4.5}, there exist $i,k,i',k'\in\{0,\cdots,M\}$ such that
    \begin{align}\label{Cli26.4.5.ine}
        \mu(\Phi_{i,k}(\U_n)\cap\G)\ge C'K
        \quad\text{and}\quad
        \mu(\Phi_{i',k'}(\U'_n)\cap\G)\ge C'K
    \end{align}
    for sufficiently large $n$. 
    Furthermore, by Lemma~\ref{Cli26.4.2}, there exists a sequence $\{j_m\}\subset\N$ such that 
    \begin{align}\label{Cli26.4.2.ine}
    \sum_{\ell=0}^{2R}\mu([u]\cap\sigma^{-(j_m+|u|+\ell)}[v])\ge E\mu([u])\mu([v])
    \end{align}
    for every $m\in\N$ and $u,v\in\G$. 
    Let $\D=\Phi_{i,k}(\U_n)\cap\G$, $\D'=\Phi_{i',k'}(\U'_n)\cap\G$ and let $[\mathcal{F}]\ceq\bigcup_{w\in\mathcal{F}}[w]$ for $\mathcal{F}\subset\L$. 
    Since $\D,\D'\subset\G$, \eqref{Cli26.4.2.ine} implies
    \begin{align*}
        \sum_{\ell=0}^{2R}\mu([\D]\cap\sigma^{-(j_m+n-i-k+\ell)}[\D'])
        &=\sum_{\ell=0}^{2R}\sum_{\substack{u\in\D\\v\in\D'}}\mu([u]\cap\sigma^{-(j_m+n-i-k+\ell)}[v])\\
        &\ge\sum_{\substack{u\in\D\\v\in\D'}}E\mu([u])\mu([v])
        =E\mu([\D])\mu([\D'])
    \end{align*} 
    for every $m\in\N$. 
    Therefore, 
    \begin{align}\label{ine.erg}
        \sum_{\ell=0}^{2R}\mu([\D]\cap\sigma^{-(j_m+n-i-k+\ell)}[\D'])\ge EC'^2K^2
    \end{align}
    by \eqref{Cli26.4.5.ine}.

    On the other hand, since $A$ is $\s$-invariant, we have
    \begin{align*}
        \mu([\D]\cap\s^{-\ell}[\D'])
        &\le\mu([\D']\cap A)+\mu([\D]\cap A^c)=\mu(A)\nu([\D'])+\mu(A^c)\nu'([\D])
    \end{align*}
    for all $\ell\in\N$. 
    By (ii-1) and (ii-2), we obtain $\mu([\D]\cap\s^{-\ell}[\D'])\le\zeta$. 
    Hence
    \begin{align*}
        \sum_{\ell=0}^{2R}\mu([\D]\cap\sigma^{-(j_m+n-i-k+\ell)}[\D'])\le (2R+1)\zeta<EC'^2K^2
    \end{align*}
    for every $m\in\N$. 
    This contradicts \eqref{ine.erg}. 
\end{proof}

\subsection{Uniqueness}
Theorem~\ref{mainunique} follows from the following proposition.
\begin{prop}
    $\mu$ is the unique equilibrium state for $\v$. 
\end{prop}
\begin{proof}
    Suppose that there exists an equilibrium state $\nu\neq\mu$ for $\v$.
    Since the ergodic components of an equilibrium state are equilibrium states, we may assume that $\nu$ is ergodic. 
    Then $\nu\perp\mu$. 
    Let $M,K$ be as in Lemma~\ref{Cli26.4.5}. 
    Fix $0<\zeta<\min\{\frac{1}{2},C'K\}$. 
    By $\nu\perp\mu$ and Lemma~\ref{Cli26.4.6}, there exist $\U\subset\L$ and $n_2$ such that
    \begin{enumerate}
        \item $\nu(\U_n)\ge 1-\zeta$ for every $n\in \N$;
        \item $\mu(\Phi_{i,k}(\U_n))\le\zeta$ for every $i,k\in\N_0$ and every $n\ge2(n_2+\max\{i,k\})$. 
    \end{enumerate}
    Since $\nu(\U_n)\ge\frac{1}{2}$, we have
    \begin{align*}
        \mu(\Phi_{i,k}(\U_n)\cap\G)\ge C'K
    \end{align*}
    for some $i,k\in\{0,\cdots,M\}$ and sufficiently large $n\in\N$. 
    Therefore, 
    \begin{align*}
        C'K\le\mu(\Phi_{i,k}(\U_n))\le\zeta,
    \end{align*}
    which is a contradiction. 
\end{proof}

\subsection*{Acknowledgement}
This work was supported by JST SPRING, Grant Number JPMJSP2127.

\bibliographystyle{alpha}
\bibliography{references}

\end{document}